\documentclass[12pt,a4paper]{article}
\usepackage[textwidth=158mm,textheight=238mm,centering,headheight=14pt,headsep=6mm,footskip=11mm]{geometry}
\usepackage[T1]{fontenc}
\usepackage{lmodern}
\usepackage{amsmath,amssymb,amsthm,physics}
\usepackage{graphicx,xcolor}
\usepackage[font=small,labelfont=bf,labelsep=period]{caption}
\usepackage{microtype,fancyhdr,needspace,titlesec}
\usepackage[hidelinks,pdftitle={Sanity in Gaussianity},pdfauthor={Mengwu Guo},pdfsubject={Theoretical minimum for Gaussian process modeling}]{hyperref}

\titleformat{\section}{\normalfont\Large\bfseries}{\thesection.}{0.65em}{}
\titleformat{\subsection}{\normalfont\large\bfseries}{\thesubsection.}{0.65em}{}
\titlespacing*{\section}{0pt}{2.6ex plus .6ex minus .3ex}{1.4ex}
\titlespacing*{\subsection}{0pt}{2.1ex plus .5ex minus .3ex}{.9ex}
\allowdisplaybreaks[1]
\numberwithin{equation}{section}
\renewcommand{\boxed}[1]{#1}
\colorlet{blue}{black}
\colorlet{red}{black}
\newcommand{\edpunct}[1]{\mathpunct{#1}}
\theoremstyle{plain}
\newtheorem{theorem}{Theorem}[section]
\newtheorem{proposition}[theorem]{Proposition}
\newtheorem{corollary}[theorem]{Corollary}
\theoremstyle{definition}
\newtheorem{definition}[theorem]{Definition}
\theoremstyle{remark}
\newtheorem{remark}[theorem]{Remark}

\begin{document}
	
\pagenumbering{roman}
\thispagestyle{empty}

\begin{center}
  \vspace*{15mm}
  {\LARGE\bfseries Sanity in Gaussianity\footnote{This title popped into the author's head on a flight sometime in 2024.}\par}
  \vspace{5mm}
  {\large \textit{Theoretical minimum for Gaussian process modeling}\footnote{The phrase \textit{theoretical minimum} is borrowed from the series of books on theoretical physics by Leonard Susskind and his collaborators.}\par}
  \vspace{10mm}
  {\large Mengwu Guo\par}
  \vspace{2mm}
   {\textit{Centre for Mathematical Sciences, Lund University, Sweden}\par}
   \vspace{2mm}
   {\texttt{mengwu.guo@math.lu.se}\par}
  \vspace{5mm}
  {\today\par}
\end{center}

\vspace{10mm}
\begin{abstract}
\noindent These notes provide a concise treatment of the mathematical foundations of Gaussian process modeling, with an emphasis on the connections between Bayesian inference, variational formulations, reproducing kernel Hilbert spaces, and approximation theory. Particular attention is devoted to the equivalence of weight-space and function-space formulations, the variational characterization of kernel-based predictors, and the relationship between posterior uncertainty and deterministic interpolation error estimates. The aim is to facilitate a coherent mathematical understanding of Gaussian process modeling.

\end{abstract}
\clearpage

{\small\tableofcontents}
\clearpage

\pagenumbering{arabic}

\section{Introduction}\label{sec:introduction}

These notes grew out of a set of slides that I originally prepared for the students and postdoctoral researchers in my research group to help them become familiar with Gaussian process modeling. They are primarily intended for educational purposes, particularly for readers with a basic background in numerical analysis and scientific computing who wish to acquire a mathematical understanding of Gaussian process modeling before undertaking a more systematic study of the subject.

Gaussian process modeling can be viewed from several mathematical perspectives, including Bayesian inference, variational formulations, reproducing kernel Hilbert spaces, and approximation theory. Each perspective offers its own mathematical tools and interpretation. Rather than treating these perspectives separately, my intention is to emphasize the connections among them. In an age when learning materials are abundant and AI tools increasingly facilitate the acquisition of technical knowledge, I believe that developing a high-level understanding of a subject (by recognizing its underlying mathematical structure and the connections between seemingly different formulations) is becoming increasingly important. These notes are written with this objective in mind. They are not intended to provide a comprehensive treatment of Gaussian process modeling, but rather to serve as an accessible mathematical introduction and, hopefully, an appetizer for further reading.

We will begin with Gaussian process regression and its Bayesian interpretation in Section 2. In Section 3, we will examine the weight-space formulation and establish its equivalence to the function-space formulation, followed by a discussion of Bayesian kriging. Section 4 will develop a variational interpretation through constrained optimization and primal–dual formulations. We will then extend the variational perspective to reproducing kernel Hilbert spaces in Section 5, where we will cover the representer theorem, kernel ridge regression, and optimal recovery. Finally, Section 6 will address kernel interpolation from the perspective of orthogonal projection and deterministic error estimation, revealing a connection between the interpolation power function and the posterior variance in Gaussian process regression.

For readers wishing to pursue these topics in greater depth, I recommend a few classical texts and a recent monograph. Rasmussen and Williams \cite{rasmussen2006} provide a systematic treatment of Gaussian process modeling, while Schölkopf and Smola \cite{scholkopf2002} develop kernel methods from the perspectives of statistical learning, regularization, and optimization. Berlinet and Thomas-Agnan \cite{berlinet2004} present the mathematical foundations of reproducing kernel Hilbert spaces and their applications in probability and statistics, whereas Wendland \cite{wendland2005} develops the approximation-theoretic perspective on kernel methods. Particularly relevant to the motivation of these notes is the recent monograph by Kanagawa et al.~\cite{kanagawa2026}, which provides an extensive treatment of the connections and equivalences between Gaussian process and reproducing kernel Hilbert space methods.

\section{Gaussian process regression}\label{sec:gpr}

Gaussian process regression (GPR) is based on a probability law for the unknown function. Conditioning on the observations determines the posterior mean and covariance, which characterize the predictor and its uncertainty, respectively. The posterior formulas derived in this section will also serve as the basis for the variational formulations in Sections~\ref{sec:optimization} and~\ref{sec:rkhs}.

\subsection{Prior, observations, and marginal distribution}

Let $\vb*{X}=[~\vb*{x}_1~|~\vb*{x}_2~|~\cdots~|~\vb*{x}_n~]$ denote the training inputs and $\vb*{y}=(y_1,y_2,\cdots,y_n)^\top$ the corresponding observations. Suppose that the observed input--output pairs $(\vb*{X},\vb*{y})$ consist of possibly noisy evaluations of an unknown function $f: \mathcal{D}\subset\mathbb{R}^d\to\mathbb{R}$, $\vb*{x}\mapsto f(\vb*{x})$. In GPR, a prior is specified through the joint distributions of the function values.

\begin{definition}[Gaussian process]\label{def:gp}
A Gaussian process (GP) is a collection of random variables indexed by a set $\mathcal{D}$ for which every finite subcollection has a joint normal distribution.
\end{definition}

The mean and covariance functions determine the law of a GP. We adopt a GP prior for the regression function,
\begin{equation}\label{eq:gp-prior}
 f(\vb*{x})\sim \mathcal{GP}(m(\vb*{x}),\kappa(\vb*{x},\vb*{x}')),
\end{equation}
where this notation means that $f$ follows a GP with mean function $m$ and covariance kernel $\kappa$, i.e.,
\begin{equation*}
\begin{split}
 \mathbb{E}[f(\vb*{x})]&=m(\vb*{x}),\qquad\text{and}\\
 \mathbb{C}ov[f(\vb*{x}),f(\vb*{x}')]&=\mathbb{E}[(f(\vb*{x})-m(\vb*{x}))(f(\vb*{x}')-m(\vb*{x}'))].
\end{split}
\end{equation*}
An example of the covariance kernel $\kappa$ is the squared exponential kernel with automatic relevance determination (ARD-SE),
\begin{equation}\label{eq:ard-se}
 \kappa(\vb*{x},\vb*{x}')=\sigma^{2}\exp\left(-\frac{1}{2}\sum_{j=1}^{d}\frac{(x_j-x'_j)^2}{\ell_j^2}\right),
\end{equation}
where $\sigma^2$ denotes the signal variance and $\ell_j>0$ the lengthscale in the $j$-th coordinate direction.

We assume that the observation errors are Gaussian, mutually independent, and independent of the process. At the training inputs, write $f(\vb*{X})$ for the column vector of function values. The observation model reads
\begin{equation}\label{eq:obs-vector}
 \vb*{y}=f(\vb*{X})+\vb*{\epsilon},\qquad \vb*{\epsilon}\sim\mathcal{N}(\vb*{0},\sigma_\epsilon^2\vb*{I}_n).
\end{equation}
Let $m(\vb*{X})$ denote the column vector of the corresponding mean values and $\vb*{K}=\kappa(\vb*{X},\vb*{X})$ the Gram matrix with entries $K_{ij}=\kappa(\vb*{x}_i,\vb*{x}_j)$. The marginal law of $\vb*{y}$ is
\begin{equation}\label{eq:obs-marginal}
 \vb*{y}|\vb*{X}\sim\mathcal{N}(m(\vb*{X}),\vb*{K}_\epsilon),\quad \vb*{K}_\epsilon=\mathbb{C}ov[\vb*{y}|\vb*{X}]=\kappa(\vb*{X},\vb*{X})+\sigma_\epsilon^2\vb*{I}_n.
\end{equation}

\subsection{Gaussian conditioning and posterior prediction}

The posterior process follows from the following standard finite-dimensional Gaussian conditioning result.

\begin{proposition}[Gaussian conditioning]\label{prop:conditioning}
Let $\vb*{r}$ be a Gaussian random vector, $\vb*{r}\sim\mathcal{N}(\vb*{h},\vb*{C})$, and partition $\vb*{r}$ into subvectors $\vb*{r}_a$ and $\vb*{r}_b$. Write the partition and the corresponding mean and covariance as
\begin{equation}
		\vb*{r}=\begin{bmatrix} \vb*{r}_a \\ \vb*{r}_b \end{bmatrix}\,,\quad 
		\vb*{h}=\begin{bmatrix} \vb*{h}_a \\ \vb*{h}_b \end{bmatrix}\,,\quad 
		\vb*{C}=\begin{bmatrix} \vb*{C}_{aa} & \vb*{C}_{ab} \\ \vb*{C}_{ba} & \vb*{C}_{bb} \end{bmatrix}\,.
	\end{equation}
Suppose that $\vb*{C}_{aa}$ is nonsingular. The conditional law of $\vb*{r}_b$ given $\vb*{r}_a$ is Gaussian, $\vb*{r}_b|\vb*{r}_a\sim\mathcal{N}(\vb*{h}_{b|a}, \vb*{C}_{b|a})$, where
\begin{equation}
		\begin{split}
			\vb*{h}_{b|a} & = \vb*{h}_b + \vb*{C}_{ba}\vb*{C}_{aa}^{-1}(\vb*{r}_a-\vb*{h}_a)\,,\\
			\vb*{C}_{b|a} & = \vb*{C}_{bb} -\vb*{C}_{ba}\vb*{C}_{aa}^{-1}\vb*{C}_{ab}\,.
		\end{split}
	\end{equation}

\end{proposition}

\begin{figure}[!htbp]
\centering
\includegraphics[width=.5\linewidth]{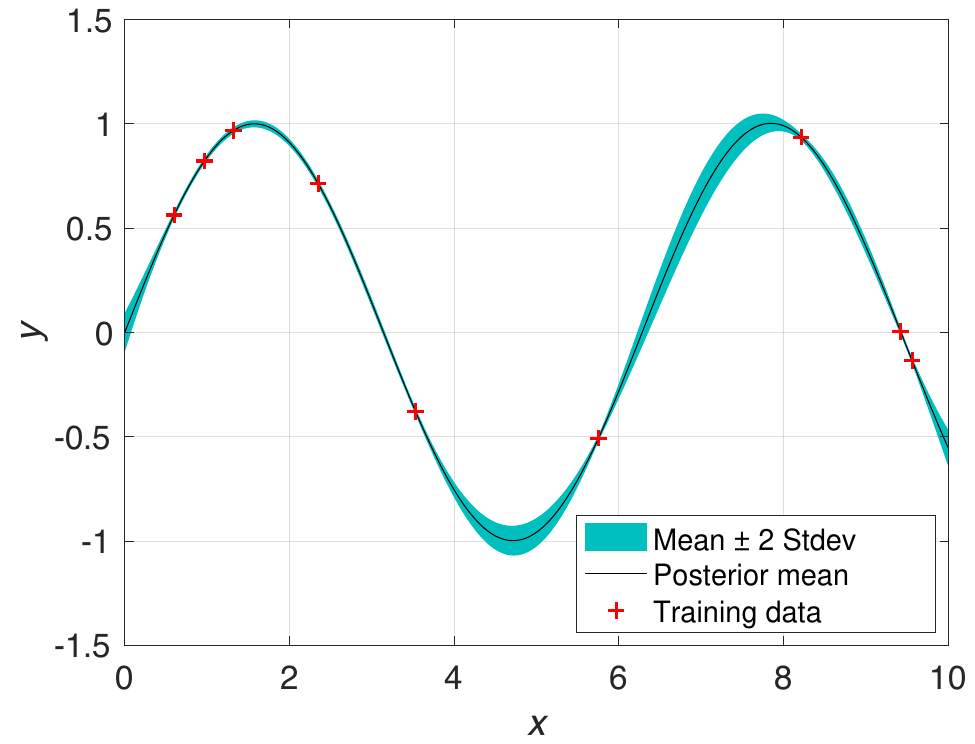}
\caption{Gaussian process regression of $f(x)=\sin x$. The crosses denote the training observations, the curve the posterior mean, and the shaded region the pointwise uncertainty band ($\pm 2$ posterior standard deviations).}\label{fig:gpr}
\end{figure}

Proposition~\ref{prop:conditioning} applies to the joint law of the noisy observations and any finite collection of test values, provided the observation covariance $\vb*{K}_\epsilon$ is nonsingular. Strictly positive noise variance suffices for this condition. Conditional on the training data $(\vb*{X},\vb*{y})$, the process of latent function values is again Gaussian. In the following formula, the GP notation refers to the entire indexed family of test values:
\begin{equation}\label{eq:gpr-predictive}
				\begin{split}
					f^*(\vb*{x})|~ \vb*{X},\vb*{y} & ~\sim~\mathcal{GP}(m^*(\vb*{x}),\kappa^*(\vb*{x},\vb*{x}'))\\
					m^*(\vb*{x}) & = m(\vb*{x})+\kappa(\vb*{x},\vb*{X})\vb*{K}_{\epsilon}^{-1}(\vb*{y}-m(\vb*{X}))\\
					\kappa ^*(\vb*{x},\vb*{x}') & = \kappa(\vb*{x},\vb*{x}')-\kappa(\vb*{x},\vb*{X})\vb*{K}_{\epsilon}^{-1}\kappa(\vb*{X},\vb*{x}')\edpunct{.}
				\end{split}
			\end{equation}
Here $f^*$ denotes the posterior process of the latent function $f$, with mean function $m^*$ and covariance kernel $\kappa^*$; the posterior mean serves as the point predictor. In \eqref{eq:gpr-predictive} we use the notation
\[
\kappa(\vb*{x},\vb*{X})=(\kappa(\vb*{x},\vb*{x}_1),\cdots,\kappa(\vb*{x},\vb*{x}_n)),
\qquad
\kappa(\vb*{X},\vb*{x}')=\kappa(\vb*{x}',\vb*{X})^\top.
\]		
 Figure~\ref{fig:gpr} illustrates the predictive mean and uncertainty in \eqref{eq:gpr-predictive}. 

Moreover, the hyperparameters (for example, $\vb*{\theta}=\{\sigma^2,\ell_1,\cdots,\ell_d,\sigma_\epsilon^2\}$ in the ARD-SE model) may be determined by maximizing the log marginal likelihood,
\begin{equation}
		\log p(\vb*{y}|\vb*{X},\vb*{\theta})= -\frac{1}{2}(\vb*{y}-m(\vb*{X}))^\top\vb*{K}_{\epsilon}^{-1}(\vb*{\theta})(\vb*{y}-m(\vb*{X}))-\frac{1}{2}\log\abs{\vb*{K}_{\epsilon}(\vb*{\theta})}-\frac{n}{2}\log(2\pi)\edpunct{.}
	\end{equation}

\begin{remark}[Interpolation]\label{rem:gpr-interpolation}
In the noise-free case ($\sigma_\epsilon^2 =0$), assuming that the Gram matrix $\vb*{K}$ is nonsingular, the predictive mean interpolates the observations, $m^*(\vb*{X}) = \vb*{y}$. Furthermore, whenever $\vb*{x}$ or $\vb*{x}' \in \{\vb*{x}_1, \cdots, \vb*{x}_n \}$, one has $\kappa^*(\vb*{x},\vb*{x}') = 0$.

\end{remark}
\begin{remark}[Variance reduction]
Conditioning reduces the pointwise variance: $\kappa^*(\vb*{x},\vb*{x})\leq\kappa(\vb*{x},\vb*{x})$. Indeed, the subtracted quadratic form in \eqref{eq:gpr-predictive} is nonnegative by positive definiteness of $\vb*{K}_\epsilon$.
\end{remark}
\begin{remark}[Residual at the training inputs]
For nonsingular $\vb*{K}_\epsilon$, the residual at the training inputs can be expressed in terms of the coefficient vector $\vb*{\alpha} = \vb*{K}_{\epsilon}^{-1}(\vb*{y}-m(\vb*{X}))$ as follows:
\begin{equation}\label{eq:gpr-residual}
			m^*(\vb*{X}) = m(\vb*{X}) + (\vb*{K}_{\epsilon}-\sigma_\epsilon^2\vb*{I})\vb*{\alpha} = \vb*{y} - \sigma_\epsilon^2 \vb*{\alpha}\,.
		\end{equation}
Thus the residual at the training inputs is proportional to $\sigma_\epsilon^2$ in the sense of \eqref{eq:gpr-residual}. Note that the coefficient vector itself also depends on the noise variance.
\end{remark}

\subsection{Bayesian inference and conditional independence}

An alternative interpretation of the predictive law uses the latent training values $\vb*{f}=f(\vb*{X})$ as integration variables. In the following, the training and test inputs are fixed. For $\sigma_\epsilon^2>0$, and whenever the densities exist, marginalization and the definition of conditional density give the first two equalities below; conditional independence, as explained in \eqref{eq:conditional-independence}, gives the last:
\begin{equation}\label{eq:bayespred1}
\begin{aligned}
			p(f^*|\vb*{y}) &= \int p(f^*, \vb*{f} | \vb*{y})~\dd \vb*{f} = \frac{1}{p(\vb*{y})}\int p(f^*,\vb*{f})p(\vb*{y}|f^*,\vb*{f})~\dd \vb*{f} \\
&= \frac{1}{p(\vb*{y})}\int p(f^*,\vb*{f})p(\vb*{y}|\vb*{f})~\dd \vb*{f}\,.
\end{aligned}
\end{equation}
Equivalently, one may first compute the posterior density of $\vb*{f}$:
\begin{equation}
		p(\vb*{f}|\vb*{y}) = \frac{1}{\underbrace{p(\vb*{y})}_\text{marginal likelihood}} \underbrace{p(\vb*{f})}_\text{prior} \underbrace{p(\vb*{y}|\vb*{f})}_\text{likelihood}\,.
	\end{equation}
Marginalizing this density against the conditional predictive law gives
\begin{equation}\label{eq:bayespred2}
		\begin{split}
		p(f^*|\vb*{y}) = \int p(f^*|\vb*{f},\vb*{y})p(\vb*{f}|\vb*{y})~\dd \vb*{f} = \int p(f^*|\vb*{f})p(\vb*{f}|\vb*{y})~\dd \vb*{f}\,,
		\end{split}
	\end{equation}
which is consistent with \eqref{eq:bayespred1}.

The conditional independence relations underlying \eqref{eq:bayespred1} and \eqref{eq:bayespred2} are, respectively,
\begin{equation}\label{eq:conditional-independence}
		p(\vb*{y}|f^*,\vb*{f}) = p(\vb*{y}|\vb*{f})\quad \text{and}\quad p(f^*|\vb*{f},\vb*{y}) = p(f^*|\vb*{f})\,.
	\end{equation}
Both relations express the same property of the observation model: once the latent training values are known, the observations supply no further information about the latent prediction. To see the connection with ordinary independence, recall that events $A$ and $B$ are independent if $P(AB) = P(A)P(B)$, so that $P(A) = P(A|B)$ and $P(B)=P(B|A)$ when the conditioning probabilities are positive. Applying the same reasoning to the conditional joint law of $\vb*{y}$ and $f^*$ given $\vb*{f}$ gives the identities above. The argument relies on conditional independence, not Gaussianity.

\section{Weight-space view}\label{sec:weights}

A GP with a finite-rank covariance kernel can be constructed from a finite set of basis functions and a Gaussian coefficient vector. The predictive law can then be obtained either by inference on the coefficients or directly by conditioning the induced GP on the observations.

\subsection{Linear model and posterior distribution}\label{subsec:linear}

Consider a regression model linear in the coefficient vector $\vb*{w}$,
\begin{equation}
		f(\vb*{x})= \sum_{i=1}^{r} w_i\phi_i(\vb*{x}) =  \vb*{w}^\top\vb*{\phi}(\vb*{x})\,,
	\end{equation}
where $\vb*{\phi}(\vb*{x})$ collects $r$ prescribed basis functions and $\vb*{w}$ denotes the vector of unknown coefficients. In Bayesian linear regression, inference amounts to determining the posterior law of $\vb*{w}$.

For inference, the data $(\vb*{\Phi},\vb*{y})$ associated with $\vb*{w}$ consist of the observation vector $\vb*{y}=\{y_1,\cdots,y_n\}^\top\in \mathbb{R}^n$ at input locations collected in $\vb*{X}$, namely $\{\vb*{x}_1,\cdots,\vb*{x}_n\}$, and the design matrix $\vb*{\Phi}= [~\vb*{\phi}(\vb*{x}_1)~\cdots~\vb*{\phi}(\vb*{x}_n)~]^\top\in \mathbb{R}^{n\times r}$.

Assume that the observation variance $\sigma_\epsilon^2$ is positive and the coefficient prior covariance $\vb*{A}$ is positive definite. The Gaussian observation model determines the likelihood,
\begin{equation}
		\vb*{y}-\vb*{\Phi}\vb*{w} \sim \mathcal{N}(\vb*{0},\sigma_\epsilon^2 \vb*{I}_n)\,,\quad p(\vb*{y}|\vb*{w},\vb*{\Phi}) \propto \exp\bigg( -\frac{1}{2 \sigma_\epsilon^2}\|\vb*{y}-\vb*{\Phi}\vb*{w}\|^2  \bigg)\edpunct{,}
	\end{equation}
and the prior density is specified by\footnote{For any positive-definite matrix $\vb*{M}$, we use the weighted norm $\|\vb*{v}\|_{\vb*{M}}^2=\vb*{v}^\top\vb*{M}\vb*{v}$ throughout these notes. An unsubscripted vector norm is Euclidean.}
\begin{equation}
		\vb*{w} \sim \mathcal{N}(\vb*{w}_0,\vb*{A})\,,\quad p(\vb*{w}) \propto \exp\bigg( -\frac{1}{2}\|\vb*{w}-\vb*{w}_0\|_{\vb*{A}^{-1}}^2  \bigg)\edpunct{.}
	\end{equation}

By Bayes' rule, the posterior density of $\vb*{w}$ given $(\vb*{\Phi},\vb*{y})$ is proportional to the product of the likelihood and the prior density. Completing the square in $\vb*{w}$ gives
\begin{equation}
		\begin{split}
			p(\vb*{w}|\vb*{y},\vb*{\Phi}) = \frac{p(\vb*{y}|\vb*{w},\vb*{\Phi})p(\vb*{w})}{p(\vb*{y}|\vb*{\Phi})} \propto &~ p(\vb*{y}|\vb*{w},\vb*{\Phi})p(\vb*{w}) \\
			\propto &~ \exp\bigg(-\frac{1}{2\sigma_\epsilon^2}\|\vb*{y}-\vb*{\Phi}\vb*{w}\|^2-\frac{1}{2}\|\vb*{w}-\vb*{w}_0\|_{\vb*{A}^{-1}}^2\bigg) \\
			\propto &~ \exp\bigg( -\frac{1}{2}\|\vb*{w}-\vb*{b}\|_{\vb*{C}^{-1}}^2 \bigg)\,.
		\end{split} 
	\end{equation}
The posterior is therefore Gaussian, with mean and covariance
\begin{equation}\label{posterior}
		\begin{split}
			\vb*{b} & = \vb*{w}_0 + (\vb*{\Phi}^\top\vb*{\Phi}+\sigma_\epsilon^2\vb*{A}^{-1})^{-1}\vb*{\Phi}^\top(\vb*{y}-\vb*{\Phi}\vb*{w}_0)\,,\\
			\text{and}\quad \vb*{C} & = \sigma_\epsilon^2 (\vb*{\Phi}^\top\vb*{\Phi}+\sigma_\epsilon^2\vb*{A}^{-1})^{-1}\,.
		\end{split}
	\end{equation}
\begin{remark}[MAP estimation]
The posterior mean $\vb*{b}$ is also the maximum \emph{a posteriori} (MAP) estimate and coincides with the Tikhonov-regularized least-squares estimator.
\end{remark}

\subsection{Prediction and equivalence of the two formulations}

The posterior law of $\vb*{w}$ induces a predictive law for $f^*(\vb*{x}) = \vb*{w}^\top\vb*{\phi}(\vb*{x})$ at any test location ${\vb*{x}}$. Since the prediction is a deterministic function of the coefficient vector, marginalization gives
\begin{equation}
		p(f^*|\vb*{\phi}(\vb*{x}),\vb*{y},\vb*{\Phi}) = \int \underbrace{p(f^*|\vb*{w}, \vb*{\phi}(\vb*{x}))}_{\delta(f^* - \vb*{w}^\top\vb*{\phi}(\vb*{x}))} p(\vb*{w}|\vb*{y},\vb*{\Phi})~ \dd\vb*{w}\,.
	\end{equation}
Here $\delta$ denotes the Dirac delta distribution; the conditional law is concentrated at $\vb*{w}^\top\vb*{\phi}(\vb*{x})$.
The predictive law of the function $f^*$ is thus a GP indexed by $\vb*{x}\in\mathcal{D}$, with distribution
\begin{equation}\label{prediction}
		f^*(\vb*{x})|\vb*{y},\vb*{\Phi} \sim \mathcal{GP} \Big(\vb*{\phi}^\top(\vb*{x})\vb*{b},\vb*{\phi}^\top(\vb*{x})\vb*{C}\vb*{\phi}(\vb*{x}') \Big)\,.
	\end{equation}
This law is the push-forward of the coefficient posterior. To compare it with the conditioning formula \eqref{eq:gpr-predictive}, we write the mean and covariance in the two representations.

\medskip\noindent\emph{Weight-space representation.}\enspace Under the observation model $\vb*{y}=f(\vb*{X})+\vb*{\epsilon}$, the prior is given by
\[
 f(\vb*{x})=\vb*{w}^\top\vb*{\phi}(\vb*{x}),\qquad \text{with }\vb*{w}\sim\mathcal{N}(\vb*{w}_0,\vb*{A}),
\]
and the posterior process $f^*(\vb*{x})|\vb*{X},\vb*{y}\sim\mathcal{GP}(m^*,\kappa^*)$ has mean and covariance
\[
 m^*(\vb*{x})=\vb*{\phi}^\top(\vb*{x})\vb*{b},\qquad \kappa^*(\vb*{x},\vb*{x}')=\vb*{\phi}^\top(\vb*{x})\vb*{C}\vb*{\phi}(\vb*{x}').
\]
For a dense direct method the cost of the matrix inversion is $\mathcal{O}(r^3)$.

\medskip\noindent\emph{Function-space representation.}\enspace Under the same observation model $\vb*{y}=f(\vb*{X})+\vb*{\epsilon}$, the coefficient prior induces the GP $f(\vb*{x})\sim\mathcal{GP}(m,\kappa)$ with
\[
 m(\vb*{x})=\vb*{\phi}^\top(\vb*{x})\vb*{w}_0,\qquad \kappa(\vb*{x},\vb*{x}')=\vb*{\phi}^\top(\vb*{x})\vb*{A}\vb*{\phi}(\vb*{x}').
\]
The conditional law $f^*(\vb*{x})|\vb*{X},\vb*{y}\sim\mathcal{GP}(m^*,\kappa^*)$ is then characterized by
\[
\begin{split}
 m^*(\vb*{x})&=m(\vb*{x})+\kappa(\vb*{x},\vb*{X})\vb*{K}_{\epsilon}^{-1}(\vb*{y}-m(\vb*{X})),\qquad\text{and}\\
 \kappa^*(\vb*{x},\vb*{x}')&=\kappa(\vb*{x},\vb*{x}')-\kappa(\vb*{x},\vb*{X})\vb*{K}_{\epsilon}^{-1}\kappa(\vb*{X},\vb*{x}').
\end{split}
\]
For the function-space representation, dense matrix inversion has cost $\mathcal{O}(n^3)$. The relative dimensions of the coefficient and observation spaces thus influence the computational choice of representation.

\begin{proposition}[Equivalence of weight-space and function-space prediction]\label{prop:equivalence}
Consider a linear basis-function model with a Gaussian coefficient prior having positive-definite covariance and mutually independent Gaussian observation errors of strictly positive common variance, independent of the coefficient vector. The predictive Gaussian law obtained from the posterior of the coefficient vector coincides with that obtained by conditioning the induced GP on the observations.
\end{proposition}
\begin{proof}
For Gaussian laws it suffices to establish equality of the mean and covariance functions. The equality for the mean is

\[
\vb*{\phi}^\top(\vb*{x}) \vb*{b} =  m(\vb*{x}) + \kappa(\vb*{x},\vb*{X})\vb*{K}_{\epsilon}^{-1}(\vb*{y}-m(\vb*{X}))\edpunct{.}
\]
On substituting the posterior coefficient mean, the left-hand side becomes
\[
\vb*{\phi}^\top(\vb*{x})\vb*{w}_0 +\vb*{\phi}^\top(\vb*{x}) (\vb*{\Phi}^\top\vb*{\Phi}+\sigma_\epsilon^2\vb*{A}^{-1})^{-1}\vb*{\Phi}^\top(\vb*{y}-\vb*{\Phi}\vb*{w}_0)\edpunct{,}
\]
whereas the right-hand side becomes
\[
\vb*{\phi}^\top(\vb*{x})\vb*{w}_0 + \vb*{\phi}^\top(\vb*{x})\vb*{A}\vb*{\Phi}^\top(\vb*{\Phi}\vb*{A}\vb*{\Phi}^\top+\sigma_\epsilon^2 \vb*{I})^{-1}(\vb*{y}- \vb*{\Phi}\vb*{w}_0)
\edpunct{.}
\]
To establish equality, it suffices to verify the matrix identity

\[
(\vb*{\Phi}^\top\vb*{\Phi}+\sigma_\epsilon^2\vb*{A}^{-1})^{-1}\vb*{\Phi}^\top = \vb*{A}\vb*{\Phi}^\top(\vb*{\Phi}\vb*{A}\vb*{\Phi}^\top+\sigma_\epsilon^2 \vb*{I})^{-1}\edpunct{.}
\]
Indeed, multiplication on the left by $\vb*{\Phi}^\top\vb*{\Phi}+\sigma_\epsilon^2\vb*{A}^{-1}$ and on the right by $\vb*{\Phi}\vb*{A}\vb*{\Phi}^\top+\sigma_\epsilon^2 \vb*{I}$ reduces both sides to the same matrix. Both multiplying matrices are nonsingular under the stated assumptions.

The corresponding equality of covariance functions reads

\[
\vb*{\phi}^\top(\vb*{x})\vb*{C}\vb*{\phi}(\vb*{x}') = \kappa(\vb*{x},\vb*{x}')- \kappa(\vb*{x},\vb*{X})\vb*{K}_{\epsilon}^{-1}\kappa(\vb*{X},\vb*{x}')\edpunct{.}
\]
Substituting the posterior coefficient covariance, the left-hand side becomes
\[
\sigma_\epsilon^2\vb*{\phi}^\top(\vb*{x}) (\vb*{\Phi}^\top\vb*{\Phi}+\sigma_\epsilon^2\vb*{A}^{-1})^{-1}\vb*{\phi}(\vb*{x}')\edpunct{,}
\]
whereas the right-hand side becomes
\[
\vb*{\phi}^\top(\vb*{x}) \left[\vb*{A} - \vb*{A}\vb*{\Phi}^\top(\vb*{\Phi}\vb*{A}\vb*{\Phi}^\top+\sigma_\epsilon^2 \vb*{I})^{-1}\vb*{\Phi}\vb*{A} \right]\vb*{\phi}(\vb*{x}')
\edpunct{.}
\]
After substitution, equality follows from the identity

\[
\sigma_\epsilon^2(\vb*{\Phi}^\top\vb*{\Phi}+\sigma_\epsilon^2\vb*{A}^{-1})^{-1} = \vb*{A} - \vb*{A}\vb*{\Phi}^\top(\vb*{\Phi}\vb*{A}\vb*{\Phi}^\top+\sigma_\epsilon^2 \vb*{I})^{-1}\vb*{\Phi}\vb*{A}\edpunct{,}
\]
which is the Woodbury matrix identity in the present notation.
\end{proof}

\subsection{Bayesian kriging}

In Bayesian kriging, the linear basis-function model is augmented by a zero-mean Gaussian residual process independent of the coefficients:
\begin{equation}
		f(\vb*{x}) = \vb*{w}^\top\vb*{\phi}(\vb*{x}) + \varepsilon(\vb*{x}), \quad \varepsilon(\vb*{x})\sim \mathcal{GP}(0,s(\vb*{x},\vb*{x}'))\,.
	\end{equation}

The coefficient prior is retained, and the residual covariance matrix at the training inputs is assumed positive definite. The observations are exact values of the combined process. Independence of the residual and the coefficients gives the likelihood
\begin{equation}
		\vb*{y}-\vb*{\Phi}\vb*{w} \sim \mathcal{N}(\vb*{0},\vb*{\Sigma})~~\text{with}~~\vb*{\Sigma}=s(\vb*{X},\vb*{X})\,,\quad p(\vb*{y}|\vb*{w},\vb*{X}) \propto \exp\bigg( -\frac{1}{2}\|\vb*{y}-\vb*{\Phi}\vb*{w}\|^2_{\vb*{\Sigma}^{-1}} \bigg)\,.
	\end{equation}
As we did in Subsection~\ref{subsec:linear}, we complete the square to obtain the posterior density of $\vb*{w}$,
\begin{equation}
			p(\vb*{w}|\vb*{y},\vb*{X}) 
			\propto  \exp\bigg(-\frac{1}{2}\|\vb*{y}-\vb*{\Phi}\vb*{w}\|^2_{\vb*{\Sigma}^{-1}}-\frac{1}{2}\|\vb*{w}-\vb*{w}_0\|_{\vb*{A}^{-1}}^2\bigg) 
			\propto  \exp\bigg( -\frac{1}{2}\|\vb*{w}-\vb*{b}\|_{\vb*{C}^{-1}}^2 \bigg)\,,
	\end{equation}
in which 
\begin{equation}
		\begin{split}
			\quad \vb*{b} & = \vb*{w}_0 + \left(\vb*{\Phi}^\top\vb*{\Sigma}^{-1}\vb*{\Phi}+\vb*{A}^{-1}\right)^{-1}\vb*{\Phi}^\top\vb*{\Sigma}^{-1}(\vb*{y}-\vb*{\Phi}\vb*{w}_0)\,,\\
			\text{and}\quad \vb*{C} & =  \left(\vb*{\Phi}^\top\vb*{\Sigma}^{-1}\vb*{\Phi}+\vb*{A}^{-1} \right)^{-1}\,.
		\end{split}
	\end{equation}
The posterior mean $\vb*{b}$ is the Tikhonov-regularized \emph{generalized} least-squares estimator.

Prediction then requires averaging over the uncertainties in both the coefficients and the residual process. With the coefficients fixed, prediction of $f^*(\vb*{x})$ reduces to GPR for $\varepsilon$. Integrating over the coefficient posterior gives
\begin{equation}
		p(f^*|\vb*{x},\vb*{X},\vb*{y}) = \int p(f^*|\vb*{x},\vb*{X},\vb*{y},\vb*{w}) p(\vb*{w}|\vb*{y},\vb*{X}) ~\dd\vb*{w}\,.
	\end{equation}
Since $f(\vb*{x})$ has a GP prior
\begin{equation*}
		f(\vb*{x}) \sim \mathcal{GP}(\vb*{w}_0^\top\vb*{\phi}(\vb*{x}), \vb*{\phi}^\top(\vb*{x})\vb*{A}\vb*{\phi}(\vb*{x}')+s(\vb*{x},\vb*{x}'))\,,
	\end{equation*}
the posterior predictive process $f^*(\vb*{x})$ is also Gaussian, $f^*(\vb*{x})|\vb*{X},\vb*{y}\sim \mathcal{GP}(\hat{m},\hat{\kappa})$. Write $m^*(\vb*{x})$ and $\kappa^*(\vb*{x},\vb*{x}')$ for the conditional mean and covariance at fixed $\vb*{w}$, $\vb*{X}$, and $\vb*{y}$. The mean of the posterior predictive process is the posterior expectation of the conditional predictive mean:
\begin{equation}
		\begin{split}
		\hat{m}(\vb*{x}) = \mathbb{E}_{\vb*{w}|\vb*{y},\vb*{X}}[m^*(\vb*{x})] 
		& = \mathbb{E}_{\vb*{w}|\vb*{y},\vb*{X}}[ \vb*{w}^\top\vb*{\phi}(\vb*{x}) +s(\vb*{x},\vb*{X})\vb*{\Sigma}^{-1}(\vb*{y}-\vb*{\Phi}\vb*{w}) ]\\
		& =  \vb*{b}^\top\vb*{\phi}(\vb*{x}) +s(\vb*{x},\vb*{X})\vb*{\Sigma}^{-1}(\vb*{y}-\vb*{\Phi}\vb*{b}) \,.\\
		\end{split}
	\end{equation}

The predictive covariance admits the total-covariance decomposition into the posterior expectation of the conditional covariance and the posterior covariance of the conditional means:
\begin{equation}\label{eq:kriging-totalcov}
		\hat{\kappa}(\vb*{x},\vb*{x}') = {\color{blue}\mathbb{E}_{\vb*{w}|\vb*{y},\vb*{X}} [\kappa^*(\vb*{x},\vb*{x}')] } + {\color{red}\mathbb{C}ov_{\vb*{w}|\vb*{y},\vb*{X}}[m^*(\vb*{x}),m^*(\vb*{x}')] }\,.
	\end{equation}
The conditional covariance does not depend on the coefficient vector, so the first term of \eqref{eq:kriging-totalcov} is
\begin{equation}
		{\color{blue}\mathbb{E}_{\vb*{w}|\vb*{y},\vb*{X}} [\kappa^*(\vb*{x},\vb*{x}')]
		= s(\vb*{x},\vb*{x}') - s(\vb*{x},\vb*{X})\vb*{\Sigma}^{-1}s(\vb*{X},\vb*{x}')}\,.
	\end{equation}
For the second term, observe that the conditional mean is affine in the coefficients:
\[
m^*(\vb*{x}) = \vb*{\phi}^\top(\vb*{x})\vb*{w}+ s(\vb*{x},\vb*{X})\vb*{\Sigma}^{-1}(\vb*{y}-\vb*{\Phi}\vb*{w}) = \left(\vb*{\phi}^\top(\vb*{x}) - s(\vb*{x},\vb*{X})\vb*{\Sigma}^{-1} \vb*{\Phi} \right)\vb*{w}+s(\vb*{x},\vb*{X})\vb*{\Sigma}^{-1}\vb*{y}\edpunct{,}
\]
and hence the second term is
\begin{equation}
\begin{aligned}
&{\color{red}\mathbb{C}ov_{\vb*{w}|\vb*{y},\vb*{X}}[m^*(\vb*{x}),m^*(\vb*{x}')]} \\
={}&{\color{red}\left(\vb*{\phi}^\top(\vb*{x}) - s(\vb*{x},\vb*{X})\vb*{\Sigma}^{-1} \vb*{\Phi} \right)\vb*{C}\left(\vb*{\phi}(\vb*{x}') - \vb*{\Phi}^\top\vb*{\Sigma}^{-1} s(\vb*{X},\vb*{x}')  \right) }\,.
\end{aligned}
\end{equation}

\section{Constrained optimization}\label{sec:optimization}

The equivalence of the two predictive means has a variational counterpart. Introducing the reconstructed observations $\vb*{u}$ as additional primal variables leads to a minimization problem subject to the equality constraint $\vb*{u}=\vb*{\Phi}\vb*{w}$. The Lagrange multipliers associated with this constraint are precisely the coefficients of the kernel predictor. In Subsection~\ref{subsec:finite-rank}, we will show how these variational formulations arise as finite-dimensional instances in reproducing kernel Hilbert spaces (RKHSs).

\subsection{Regularized least squares and primal--dual variables}

In Section~\ref{sec:weights}, we obtained two expressions for the posterior predictive mean associated with the finite-rank kernel induced by the coefficient prior. These can be written as
\begin{equation}\label{eq:two-predictive-means}
	\begin{split}
		m^*(\vb*{x}) & = \vb*{\phi}^\top(\vb*{x})\vb*{w}_0 +\vb*{\phi}^\top(\vb*{x})\overbrace{  (\vb*{\Phi}^\top\vb*{\Phi}+\sigma_\epsilon^2\vb*{A}^{-1})^{-1}\vb*{\Phi}^\top (\vb*{y}-\vb*{\Phi}\vb*{w}_0) }^{\vb*{b}-\vb*{w}_0}\\
		& = \vb*{\phi}^\top(\vb*{x})\vb*{w}_0 + \underbrace{\vb*{\phi}^\top(\vb*{x})\vb*{A}\vb*{\Phi}^\top}_{\kappa(\vb*{x},\vb*{X})} \underbrace{
		(\overbrace{\vb*{\Phi}\vb*{A}\vb*{\Phi}^\top+\sigma_\epsilon^2 \vb*{I}}^{\vb*{K}_{\epsilon}})^{-1}(\vb*{y}- \vb*{\Phi}\vb*{w}_0) }_{\vb*{\alpha}}\,.
	\end{split}
\end{equation}
In the proof of Proposition~\ref{prop:equivalence}, we established the matrix identity that yields
\begin{equation}\label{eq:primal-dual-relation}
	\vb*{b}-\vb*{w}_0 = \vb*{A}\vb*{\Phi}^\top\vb*{\alpha}\,,
\end{equation}
relating the coefficient estimate $\vb*{b}$ to the vector $\vb*{\alpha}$ of the kernel representation. We now derive the same relation from a constrained minimization problem.

The posterior mean of $\vb*{w}$ is the minimizer $\vb*{b}$ of the regularized least-squares objective,
\begin{equation}\label{eq:weight-map}
		\vb*{b} = \arg\min_{\vb*{w}}\bigg\{ \frac{1}{2\sigma_\epsilon^2} \|\vb*{y}-\vb*{\Phi}\vb*{w}\|^2 + \frac{1}{2} \|\vb*{w}-\vb*{w}_0\|_{\vb*{A}^{-1}}^2  \bigg\}\,,
	\end{equation}
which can be expressed equivalently as the constrained \emph{primal} problem
\begin{equation}\label{eq:primal-constrained}
		\begin{split}
		&\min_{\vb*{w},\vb*{u}}\bigg\{ \frac{1}{2\sigma_\epsilon^2} \|\vb*{y}-\vb*{u}\|^2 + \frac{1}{2} \|\vb*{w}-\vb*{w}_0\|_{\vb*{A}^{-1}}^2  \bigg\} \\
		\text{subject to}& \quad \vb*{u} = \vb*{\Phi}\vb*{w}\,,
		\end{split}
	\end{equation}
in which $\vb*{u}$ represents the noise-free reconstruction of the observations $\vb*{y}$.

\begin{proposition}[Primal--dual characterization]
For a linear Gaussian model with positive-definite prior covariance and strictly positive observation variance, the constrained problem \eqref{eq:primal-constrained} has a unique primal solution. Its coefficient component is the posterior mean; the unique Lagrange multiplier of the equality constraint is the coefficient vector of the kernel predictor.
\end{proposition}
\begin{proof}
The Lagrangian associated with the constraint is
\begin{equation}
		L(\vb*{w},\vb*{u},\vb*{\lambda}) = \frac{1}{2\sigma_\epsilon^2} \|\vb*{y}-\vb*{u}\|^2 + \frac{1}{2} \|\vb*{w}-\vb*{w}_0\|_{\vb*{A}^{-1}}^2 + \vb*{\lambda}^\top(\vb*{u} - \vb*{\Phi}\vb*{w})\,.
	\end{equation}
Differentiation with respect to the primal variables and the multiplier gives the stationarity conditions
\begin{equation*}
		\begin{split}
			0  = \frac{\partial L}{\partial \vb*{u}} \quad &\Longrightarrow \quad \vb*{u} = \vb*{y} -\sigma_\epsilon^2 \vb*{\lambda} \,, \\
			0  = \frac{\partial L}{\partial \vb*{w}} \quad & \Longrightarrow \quad \vb*{w} = \vb*{w}_0 + \vb*{A}\vb*{\Phi}^\top\vb*{\lambda} \,,\\
			0  = \frac{\partial L}{\partial \vb*{\lambda}} \quad & \Longrightarrow \quad \vb*{u} = \vb*{\Phi}\vb*{w}\,.
		\end{split}
	\end{equation*}
The saddle point is attained for $\vb*{w} = \vb*{b}$, $\vb*{\lambda} = \vb*{\alpha}$, and $\vb*{u} = m^*(\vb*{X})$. The first of these equations recovers the residual identity \eqref{eq:gpr-residual}; the second identifies $\vb*{b}$ and $\vb*{\alpha}$ as a primal--dual pair.

The Lagrangian is strictly convex in the primal variables for each fixed multiplier and affine in the multiplier for each fixed pair of primal variables. Consequently the stationary point is a saddle point. The primal and dual optimal values agree, with the inner supremum on the left understood in the extended-real sense:
\begin{equation}
		\min_{\vb*{w},\vb*{u}} \sup_{\vb*{\lambda}} L(\vb*{w},\vb*{u},\vb*{\lambda}) = \max_{\vb*{\lambda}} \min_{\vb*{w},\vb*{u}} L(\vb*{w},\vb*{u},\vb*{\lambda})\,.
	\end{equation}
The dual problem is accordingly
\begin{equation}
		\max_{\vb*{\lambda}}  g(\vb*{\lambda})\quad \text{with} \quad g(\vb*{\lambda}):= \min_{\vb*{w},\vb*{u}} L(\vb*{w},\vb*{u},\vb*{\lambda}).
	\end{equation}
The dual function $g(\vb*{\lambda})$ is obtained by substituting the minimizing primal variables $\vb*{u} = \vb*{u}(\vb*{\lambda})$ and $\vb*{w} = \vb*{w}(\vb*{\lambda})$, obtained from the first two stationarity equations, into $L(\vb*{w}, \vb*{u},\vb*{\lambda})$. This gives
\begin{equation}\label{eq:dual-objective}
		g(\vb*{\lambda}) = \vb*{\lambda}^\top(\vb*{y} - \vb*{\Phi}\vb*{w}_0) - \frac12\|\vb*{\lambda}\|_{\vb*{K}_{\epsilon}}^2 \quad \text{with} \quad \vb*{K}_{\epsilon} = \vb*{\Phi}\vb*{A}\vb*{\Phi}^\top + \sigma_\epsilon^2 \vb*{I}_n\,,
	\end{equation}
which is strictly concave by positive definiteness of the observation covariance. Its unique maximizer is $\vb*{\alpha} = \vb*{K}_{\epsilon}^{-1}(\vb*{y} - \vb*{\Phi}\vb*{w}_0)$.
\end{proof}

\subsection{Exact observations and minimum-norm recovery}

In the preceding subsection, we assumed positive observation variance ($\sigma_\epsilon^2>0$). Consider now exact observations, $\sigma_\epsilon^2=0$, and recall that $\vb*{\Phi}\in\mathbb{R}^{n\times r}$. Suppose that $r\geq n$ and that the observation conditions are linearly independent, i.e., $\operatorname{rank}(\vb*{\Phi})=n$. This full-row-rank assumption ensures that $\vb*{y}\in\operatorname{range}(\vb*{\Phi})$ for every $\vb*{y}\in\mathbb{R}^n$. The minimum-norm recovery problem (underdetermined when $r>n$) is
\begin{equation}\label{oprec1}
		\begin{split}
			&\min_{\vb*{w}} \frac{1}{2} \|\vb*{w}-\vb*{w}_0\|_{\vb*{A}^{-1}}^2   \\
			\text{subject to}& \quad \vb*{y} = \vb*{\Phi}\vb*{w}\,.
		\end{split}
	\end{equation}
When $r>n$, the constraint $\vb*{y}=\vb*{\Phi}\vb*{w}$ does not determine $\vb*{w}$ uniquely; when $r=n$, it does. Among feasible coefficient vectors, the minimum-norm criterion selects the one nearest to $\vb*{w}_0$ in the metric induced by $\vb*{A}^{-1}$. The same principle will be used in the RKHS formulation for optimal recovery in Subsection~\ref{subsec:optimal-recovery}.

The Lagrangian is
\begin{equation}
		L(\vb*{w},\vb*{\lambda}) =  \frac{1}{2} \|\vb*{w}-\vb*{w}_0\|_{\vb*{A}^{-1}}^2 + \vb*{\lambda}^\top(\vb*{y} - \vb*{\Phi}\vb*{w})\,.
	\end{equation}
The stationarity equations are
\begin{equation*}
		\begin{split}
			0  = \frac{\partial L}{\partial \vb*{w}} \quad & \Longrightarrow \quad \vb*{w} = \vb*{w}_0 + \vb*{A}\vb*{\Phi}^\top\vb*{\lambda} \,,\\
			0  = \frac{\partial L}{\partial \vb*{\lambda}} \quad & \Longrightarrow \quad \vb*{y} = \vb*{\Phi}\vb*{w}\,.
		\end{split}
	\end{equation*}
Elimination of the primal variable gives a positive-definite system for the multiplier. Its solution and the corresponding coefficient vector are
\begin{equation*}
		\vb*{\lambda} = \vb*{\alpha} = (\vb*{\Phi}\vb*{A}\vb*{\Phi}^\top)^{-1}(\vb*{y}-\vb*{\Phi}\vb*{w}_0)\,,\quad \vb*{w} = \vb*{w}_0 + \vb*{A}\vb*{\Phi}^\top\vb*{\alpha}\,.
	\end{equation*}

The former expression is the noise-free specialization of $\vb*{\alpha}$ for the finite-rank kernel, whereas the latter is consistent with \eqref{eq:primal-dual-relation}. Positive definiteness of $\vb*{A}$ and full row rank of $\vb*{\Phi}$ ensure that $\vb*{\Phi}\vb*{A}\vb*{\Phi}^\top$ is positive definite. The objective is strictly convex and the constraint is affine. Hence the coefficient vector satisfying the stationarity conditions of the Lagrangian is the unique minimizer of the constrained problem.

\section{Reproducing kernel Hilbert spaces}\label{sec:rkhs}

In the preceding section, we formulated the variational problems in terms of a finite-dimensional coefficient prior. A formulation directly in function space is possible when point evaluation is continuous in the Hilbert space norm. The resulting reproducing identity is the basis for the finite-dimensional representation of the minimizer, without a prescribed finite-dimensional basis for the ambient space.

\subsection{Characterization of reproducing kernel Hilbert spaces}

Let $H\subset\mathbb{R}^{\mathcal{D}}$ be a real Hilbert space of functions on the index set $\mathcal{D}$,\footnote{In this and the following sections, $x$ denotes a generic index in $\mathcal{D}$. The vector-valued input $\vb*{x}\in\mathbb{R}^d$ used in the preceding sections is a special case.} endowed with the inner product $\langle \cdot, \cdot\rangle_H$.

\begin{definition}[Reproducing kernel Hilbert space]
For each point of the index set $\mathcal{D}$, define the evaluation functional $L_x (\cdot): H\to \mathbb{R}, f\mapsto f(x)$, where $x\in \mathcal{D}$. Point evaluation is linear but is not necessarily continuous in the Hilbert space norm. If $L_x(\cdot)$ is continuous for every $x\in \mathcal{D}$, then $H$ is called a \emph{reproducing kernel Hilbert space} (RKHS).
\end{definition}

\begin{remark}[Riesz representation]
By the Riesz representation theorem, for every $x\in\mathcal{D}$ there is a unique element $K_x\in H$ satisfying $f(x)=L_x(f)=\langle f,K_x\rangle_H$, $\forall f\in H$.
\end{remark}

\begin{proposition}[Symmetry and positivity of the reproducing kernel]
Let a real RKHS be given. Its reproducing kernel is symmetric and positive definite.
\end{proposition}
\begin{proof}
For $(x,y)\in \mathcal{D} \times \mathcal{D}$, evaluation of the two representing elements gives $K_x(y) = L_y (K_x) = \langle K_x, K_y \rangle_H$ and $K_y(x) = L_x(K_y) = \langle K_y, K_x \rangle_H$. By symmetry of the real inner product, $K_x(y) = K_y(x)$. Denote the common value by $\kappa(x,y)$. This defines the reproducing kernel. It follows that $K_y(\cdot) = \kappa(\cdot, y)$ and $K_x(\cdot) = \kappa(x, \cdot)$. The reproducing identities may consequently be written as
\[
f(x) = \langle f, K_x \rangle_H = \langle f, \kappa(x,\cdot) \rangle_H\edpunct{,}
\]
and
\[
\kappa(x,y)  = \langle K_x, K_y \rangle_H = \langle \kappa(x,\cdot), \kappa(y, \cdot) \rangle_H\edpunct{.}
\]
For any finite set of points in the index set and any corresponding real coefficients, the associated quadratic form is nonnegative, since
\[
\sum_{i,j} c_i c_j \kappa(x_i, x_j) = \sum_{i,j} c_i c_j \langle K_{x_i}, K_{x_j} \rangle_H = \left\|\sum_i c_i K_{x_i}\right\|_H^2 \geq 0 
\edpunct{.}
\]
This establishes positive definiteness in the non-strict sense: every such quadratic form is nonnegative, but it need not be strictly positive for nonzero coefficients.
\end{proof}
\begin{remark}[Positive-definite kernels]
Conversely, the Moore--Aronszajn theorem associates a unique RKHS with every symmetric positive-definite kernel, in the sense just established. Its Gram matrices are therefore positive semidefinite. A kernel is strictly positive definite if these quadratic forms are strictly positive for every nonzero coefficient vector at pairwise distinct points.
\end{remark}

We recall a second description of the associated space, based on the spectral representation of the kernel; see \cite{berlinet2004,kanagawa2026}.

\begin{theorem}[Mercer representation]\label{thm:mercer}
Let $\kappa$ be a continuous symmetric positive-definite kernel on a compact metric domain $\mathcal{D}$, equipped with a finite Borel measure $\mu$ of full support, that is, a positive measure on the Borel sets of $\mathcal{D}$ with $\mu(\mathcal{D})<\infty$ and $\mu(U)>0$ for every nonempty relatively open set $U\subseteq\mathcal{D}$. Mercer's theorem gives the expansion $\kappa(x,y)=\sum_i\lambda_i\varphi_i(x)\varphi_i(y)$, where $\lambda_i>0$ and $\varphi_i$ are the corresponding orthonormal eigenfunctions in $L^2(\mathcal{D},\mu)$ of the integral operator induced by $\kappa$,
\[
 (T_\kappa u)(x)=\int_{\mathcal{D}}\kappa(x,y)u(y)\,\dd\mu(y).
\]
In the Mercer expansion, the eigenfunctions associated with positive eigenvalues are taken to be their continuous representatives. Writing $L^2=L^2(\mathcal{D},\mu)$, the associated RKHS is characterized by
\begin{equation}\label{eq:mercer}
\begin{split}
 H&=\left\{ f\in\overline{\operatorname{span}\{\varphi_i\}}^{L^2}\;\Big|\;\sum_i\frac{1}{\lambda_i}\langle f,\varphi_i\rangle_{L^2}^2<\infty\right\},\\
 \langle f,g\rangle_H&:=\sum_i\frac{1}{\lambda_i}\langle f,\varphi_i\rangle_{L^2}\langle g,\varphi_i\rangle_{L^2}.
\end{split}
\end{equation}
The restriction to the closed span of the eigenfunctions with positive eigenvalues excludes the null space of the integral operator and applies also to finite-rank kernels. Under the stated assumptions, the associated RKHS consists of continuous functions, i.e., $H\subseteq C(\mathcal{D})$.
\end{theorem}

\begin{remark}[Feature maps]
The same kernel can be represented as an inner product in a Hilbert feature space $F$ with inner product $\langle\cdot,\cdot\rangle_F$. A feature map $\xi:\mathcal{D}\to F$ satisfies $\kappa(x,y)=\langle\xi(x),\xi(y)\rangle_F$. One possible choice is $F=H$, with $\xi(x)=K_x$; the Mercer expansion supplies the alternative $F=\ell^2$, with $\xi(x)=\{\sqrt{\lambda_i}\varphi_i(x)\}_i\in\ell^2$ (with zeros appended if there are only finitely many positive eigenvalues).
\end{remark}

Equivalently, the reproducing property itself may be taken as the defining condition.
\begin{definition}[Equivalent kernel characterization]
Let $H$ be a Hilbert space of real-valued functions $f$ on an index set $\mathcal{D}$. The space $H$, with inner product $\langle\cdot,\cdot\rangle_{H}$ and norm $\|f\|_H=\langle f,f \rangle_H^{1/2}$, is a \emph{reproducing kernel Hilbert space} if there exists a function $\kappa : \mathcal{D}\times \mathcal{D} \to \mathbb{R}$ such that
\begin{enumerate}
\item for every $x \in D$, $\kappa(\cdot,x)$ belongs to $H$, and
\item $\kappa$ has the reproducing property: $\langle f(\cdot),\kappa(\cdot,x)\rangle_H=f(x)$ for every $f\in H$ and $x\in D$.
\end{enumerate}
\end{definition}

The following theorem provides an explicit construction of the RKHS associated with a given kernel; see \cite{wendland2005,kanagawa2026}.

\begin{theorem}[Moore--Aronszajn construction]\label{thm:moore-aronszajn}
For every symmetric positive-definite kernel $\kappa$, there exists a unique associated RKHS $H$, given by the Hilbert-space completion of the linear span of the kernel sections,
\begin{equation}
		C_H = \left\{f(x)= \sum_{i=1}^{n} a_i \kappa(x,x_i): n \in\mathbb{N},~x_i\in\mathcal{D},~a_i\in\mathbb{R}\right\}\,.
	\end{equation}
\end{theorem}

The completion is taken with respect to the norm induced by the kernel inner product described in the following Remark.

\begin{remark}[Inner product of kernel expansions]
For $f(x)=\sum_{i=1}^{n}a_i\kappa(x,x_i)$ and $g(x)=\sum_{j=1}^{n'}a'_j\kappa(x,x'_j)$, both belonging to $H$, their inner product is determined by the kernel through the reproducing property:
\begin{equation}
		\langle f,g \rangle_H = \sum_{i=1}^n \sum_{j=1}^{n'} a_i a'_j \kappa(x_i,x'_j)\,.
	\end{equation}

\end{remark}

\subsection{Regularized least squares and the representer theorem}

The function-space analogue of regularized least squares is the variational problem
\begin{equation}\label{eq:rkhs-objective}
			\min_{f\in H} J(f), \quad 
			J(f):=
			\frac12\sum_{i=1}^n(f(x_i)-y_i)^2
			+\frac{\sigma_\epsilon^2}{2}\|f\|_H^2.
	\end{equation}

\begin{theorem}[Representer theorem]\label{thm:representer}
Let a real RKHS $H$ with reproducing kernel $\kappa$ be given, and let the regularization parameter in \eqref{eq:rkhs-objective} be strictly positive. For arbitrary real observations at finitely many points of the index set, the problem has a unique minimizing function. It admits the representation
\begin{equation}\label{eq:representer}
 f^*(x)=\sum_{i=1}^n\alpha_i\kappa(x,x_i),\qquad
 \vb*{\alpha}=\vb*{K}_\epsilon^{-1}\vb*{y},
\end{equation}
where $\vb*{K}$ is the Gram matrix with $K_{ij}=\kappa(x_i,x_j)$, and $\vb*{K}_\epsilon=\vb*{K}+\sigma_\epsilon^2\vb*{I}_n$.
\end{theorem}
\begin{proof}
The bounded evaluation functionals give a differentiable, weakly lower semicontinuous data-misfit term. The positive squared-norm penalty makes the objective coercive and strictly convex. The direct method in the Hilbert space therefore gives existence, and strict convexity gives uniqueness. At the minimizer the first variation vanishes for every $g\in H$; using the reproducing property, we obtain
\begin{align*}
		0
		&=\left.\frac{d}{d\tau}
		J(f^*+\tau g)\right|_{\tau=0}
		\\
		&=\sum_{i=1}^n(f^*(x_i)-y_i)g(x_i)
		+\sigma_\epsilon^2\langle f^*,g\rangle_H
		\\
		&=\sum_{i=1}^n(f^*(x_i)-y_i)
		\langle\kappa(\cdot,x_i),g\rangle_H
		+\sigma_\epsilon^2\langle f^*,g\rangle_H
		\\
		&=\left\langle
		\sum_{i=1}^n(f^*(x_i)-y_i)\kappa(\cdot,x_i)
		+\sigma_\epsilon^2 f^*,\;g
		\right\rangle_H.
	\end{align*}
Since $g\in H$ is arbitrary, the first element in the inner product must vanish:
\begin{equation*}
		\sigma_\epsilon^2 f^*+
		\sum_{i=1}^n(f^*(x_i)-y_i)\kappa(\cdot,x_i)=0.
	\end{equation*}
Since regularization is strictly positive, the minimizer can be written as
\begin{equation*}
		\boxed{
			f^*(x)=\sum_{i=1}^n\alpha_i\kappa(x,x_i)
		},
		\qquad
		\alpha_i=\frac{y_i-f^*(x_i)}{\sigma_\epsilon^2}.
	\end{equation*}

Evaluating this representation at the observation points and using the coefficient definition yields
\begin{equation*}
		\sigma_\epsilon^2\alpha_i+
		\sum_{j=1}^n\alpha_j\kappa(x_i,x_j)=y_i.
	\end{equation*}

In matrix form, this is the linear system
\begin{equation*}
		\boxed{
			(\vb*{K}+\sigma_\epsilon^2 \vb*{I}_n)\vb*{\alpha}=\vb*{y},
			\qquad
			\vb*{\alpha}={\vb*{K}_\epsilon}^{-1} \vb*{y}.
		}
	\end{equation*}
The Gram matrix $\vb*{K}$ is positive semidefinite by the reproducing property. Hence its positive diagonal shift $\vb*{K}_\epsilon=\vb*{K}+\sigma_\epsilon^2\vb*{I}_n$ is nonsingular, and the representation gives the unique minimizing function.
\end{proof}

The formula \eqref{eq:representer} specifies one coefficient vector; we will consider uniqueness of the representation in the following subsection.

\subsection{Kernel ridge regression and coefficient uniqueness}

Comparison of Theorem~\ref{thm:representer} with \eqref{eq:gpr-predictive} identifies the variational minimizer with the posterior mean for a zero-mean GP prior with the same kernel and observation variance. Uniqueness of this function does not, however, imply uniqueness of its kernel coefficients. To distinguish these two notions of uniqueness, restrict the minimization to the space of functions of the form
\begin{equation*}
		f(x)=\sum_{i=1}^n\alpha_i\kappa(x,x_i).
	\end{equation*}

By the reproducing property, the squared norm of such a function is
\begin{equation*}
	\|f\|_H^2 =\left\langle \sum_{i=1}^n\alpha_i\kappa(\cdot,x_i), \sum_{j=1}^n\alpha_j\kappa(\cdot,x_j) \right\rangle_H =\sum_{i,j=1}^n \alpha_i\alpha_j\kappa(x_i,x_j) =\vb*{\alpha}^\top \vb*{K}\vb*{\alpha}.
\end{equation*}
Consequently the functional minimization reduces to the finite-dimensional problem
\begin{equation}\label{eq:krr}
	\boxed{
		\min_{\vb*{\alpha}\in\mathbb R^n}\tilde J(\vb*{\alpha}),\qquad \tilde J(\vb*{\alpha}):=
		\frac12\|\vb*{K}\vb*{\alpha}-\vb*{y}\|^2
		+\frac{\sigma_\epsilon^2}{2}
		\vb*{\alpha}^\top\vb*{K}\vb*{\alpha}
		\edpunct{,}
	}
\end{equation}
which is the \emph{kernel ridge regression} problem. Differentiating the objective with respect to $\vb*{\alpha}$ gives
\begin{equation*}
		\frac{\partial\tilde J}{\partial\vb*{\alpha}}
	=
		\vb*{K}(\vb*{K}\vb*{\alpha}-\vb*{y})
		+\sigma_\epsilon^2\vb*{K}\vb*{\alpha}
	=
		\vb*{K}
		\left[
		(\vb*{K}+\sigma_\epsilon^2\vb*{I}_n)
		\vb*{\alpha}-\vb*{y}
		\right].
	\end{equation*}
The stationarity condition is
\begin{equation}\label{eq:krr-stationary}
		\boxed{
			\vb*{K}
			\left(
			\vb*{K}_\epsilon\vb*{\alpha}^*
			-\vb*{y}
			\right)= \vb{0}.
		}
	\end{equation}

If $\vb*{K}$ is nonsingular, the coefficient vector is uniquely determined: $\vb*{\alpha}^*=\vb*{K}_\epsilon^{-1}\vb*{y}$. However, the Gram matrix need not be invertible.

\begin{proposition}[Nonuniqueness of coefficients for a singular Gram matrix]
For the kernel ridge regression problem \eqref{eq:krr} with strictly positive regularization and a singular Gram matrix, the set of minimizing coefficient vectors is an affine space obtained by adding the null space of the Gram matrix to a particular minimizing coefficient vector. All these vectors represent the same minimizing function in the RKHS.
\end{proposition}
\begin{proof}
Suppose that $\vb*{K}$ is singular. Because $\vb*{K}_\epsilon$ is invertible and commutes with $\vb*{K}$, the stationarity equation \eqref{eq:krr-stationary} is equivalent to
\begin{equation*}
		\vb*{K}\vb*{K}_\epsilon
		(\vb*{\alpha}^*
		-\vb*{K}_\epsilon^{-1}\vb*{y})  = \vb*{K}_\epsilon\vb*{K}
		(\vb*{\alpha}^*
		-\vb*{K}_\epsilon^{-1}\vb*{y})  = \vb{0}
	 \quad \Rightarrow  \quad 
		\vb*{K}
		(\vb*{\alpha}^*
		-\vb*{K}_\epsilon^{-1}\vb*{y})  = \vb{0}.
	\end{equation*}
The coefficient objective $\tilde J(\vb*{\alpha})$ is convex, since its quadratic terms have positive-semidefinite Hessians. Thus stationarity characterizes its minimizers, and the set of solutions is
\begin{equation}
		\boxed{
			\vb*{\alpha}^*
			=\vb*{K}_\epsilon^{-1}\vb*{y}+\vb*{v},
			\qquad
			\vb*{v}\in\ker(\vb*{K}).
		}
	\end{equation}

The freedom in this representation does not affect the function, since the null-space contribution has zero RKHS norm:
\begin{equation*}
		\left\|
		\sum_{i=1}^n v_i\kappa(\cdot,x_i)
		\right\|_H^2
		=
		\vb*{v}^\top\vb*{K}\vb*{v}=0.
	\end{equation*}
Thus the null-space contribution is the zero element of the RKHS, and the minimizing function $f\in H$ is unique even when its coefficient representation is not. This agrees with the strict convexity of $J(f)$ for $\sigma_\epsilon^2>0$ and the uniqueness result of Theorem~\ref{thm:representer}.
\end{proof}

\subsection{Optimal recovery and minimum-norm interpolation}\label{subsec:optimal-recovery}

In the case of exact observations, the analogue of \eqref{oprec1} is norm minimization subject to interpolation constraints. Given $n$ exact observations, the problem is
\begin{equation}\label{eq:optimal-recovery}
		\boxed{
			\min_{f\in H}\frac12\|f\|_H^2,
			\qquad
			\text{subject to } f(x_i)=y_i,
			\quad i=1,\ldots,n.
		}
	\end{equation}

The dimension of the RKHS is determined by the rank of the kernel (the supremum of the ranks of its finite Gram matrices),
\begin{equation}
		\dim H=\operatorname{rank}(\kappa)\edpunct{,}
	\end{equation}
whereas the number of independent interpolation conditions is $\operatorname{rank}(\vb*{K})$, satisfying
\begin{equation}
		\operatorname{rank}(\vb*{K})
		\leq \operatorname{rank}(\kappa).
	\end{equation}

Suppose that the interpolation constraints admit at least one solution. There are two possibilities. If $\operatorname{rank}(\kappa)>
		\operatorname{rank}(\vb*{K})$, the interpolation conditions leave the function underdetermined and the minimum-norm criterion selects a unique solution. If $\operatorname{rank}(\kappa)=
		\operatorname{rank}(\vb*{K})$, the interpolation conditions alone determine the function in $H$.

For consistent data, choose any interpolant $f_0\in H$. The set of all interpolants is the affine space $f_0+\{g\in H:g(x_i)=0,\ i=1,\ldots,n\}$. The subspace of functions vanishing at the observation points is closed because the evaluation functionals are continuous. Thus the feasible affine space is nonempty and closed, and the Hilbert-space projection theorem\footnote{Every nonempty closed convex subset of a Hilbert space contains a unique point nearest to any given element of the space. Here the subset is the affine space of interpolants, and the given element is the zero function.} ensures that it contains a unique element of least norm. We now derive an explicit representation of the minimum-norm interpolant in terms of the kernel sections.

With multipliers $\alpha_i$, the Lagrangian is
\begin{equation}
		\mathcal{L}(f,\vb*{\alpha})
		=
		\frac12\|f\|_H^2
		-\sum_{i=1}^n\alpha_i(f(x_i)-y_i).
	\end{equation}

We seek a saddle point of the Lagrangian by imposing stationarity with respect to both the primal and dual variables. Taking the first variation with respect to $f$
in an arbitrary direction $g\in H$ and using the reproducing property, we obtain
\begin{align*}
		0
		=\left.
		\frac{d}{d\tau}
		\mathcal{L}(f^\star+\tau g,\vb*{\alpha})
		\right|_{\tau=0}
		=\langle f^\star,g\rangle_H
		-\sum_{i=1}^n\alpha_i g(x_i)
		=\left\langle
		f^\star-\sum_{i=1}^n\alpha_i\kappa(\cdot,x_i),
		g
		\right\rangle_H.
	\end{align*}

As $g\in H$ is arbitrary, the stationarity condition yields
\begin{equation*}
		\boxed{
			f^\star(x)=\sum_{i=1}^n\alpha_i\kappa(x,x_i).
		}
	\end{equation*}
Stationarity with respect to the multipliers recovers the interpolation conditions, which then require
\begin{equation}
		\vb*{K}\vb*{\alpha}=\vb*{y},
	\end{equation}
which is solvable if and only if $\vb*{y}\in\operatorname{range}(\vb*{K})$. Under independent interpolation conditions, $\vb*{K}$ is nonsingular, yielding the following result.

\begin{theorem}[Minimum-norm interpolation with independent conditions]\label{thm:minnorm}
Let a real RKHS $H$ with reproducing kernel $\kappa$ be given. For arbitrary real observations at finitely many points, suppose that the interpolation conditions are independent. Then the minimum-norm interpolation problem \eqref{eq:optimal-recovery} has a unique solution, given by
\begin{equation}\label{eq:minnorm-solution}
 f^\star(x)=\sum_{i=1}^n\alpha_i\kappa(x,x_i),\qquad \vb*{\alpha}=\vb*{K}^{-1}\vb*{y}.
\end{equation}
\end{theorem}
\begin{proof}
Independence of the $n$ interpolation conditions means that $
		\operatorname{rank}(\vb*{K})=n
	$. Hence $\vb*{K}$ is invertible, and the preceding stationarity calculation gives the candidate specified in \eqref {eq:minnorm-solution}.

Write any other interpolant as $\tilde f=f^\star+g$, with $g(x_i)=0$.
By the reproducing identity, the perturbation is orthogonal to the candidate, since
\begin{equation*}
		\langle f^\star,g\rangle_H
		=\sum_{i=1}^n\alpha_i g(x_i)=0.
	\end{equation*}
The Pythagorean identity therefore gives
\begin{equation*}
		\boxed{
			\|\tilde f\|_H^2
			=\|f^\star\|_H^2+\|g\|_H^2
			\geq\|f^\star\|_H^2.
		}
	\end{equation*}
Equality holds if and only if the perturbation is zero. Hence $f^\star$ is the unique interpolant of least norm.
\end{proof}

\begin{remark}[Noise-free limit]
If $\vb*{K}$ is nonsingular, the coefficient vector is also obtained as the noise-free limit of the kernel ridge regression solution:
\begin{equation}
		\lim_{\sigma_\epsilon^2\to0^+}
		\vb*{K}_\epsilon^{-1}\vb*{y}
		=\vb*{K}^{-1}\vb*{y}.
	\end{equation}

\end{remark}

\subsection{Finite-rank kernels}\label{subsec:finite-rank}

The finite-rank kernel corresponding to the linear model $f(x)=\vb*{w}^\top\vb*{\phi}(x)$ has already been considered from the perspectives of Bayesian inference (Section~\ref{sec:weights}) and constrained optimization (Section~\ref{sec:optimization}). Recall that $\kappa(x,x')=\vb*{\phi}^\top(x)\vb*{A}\vb*{\phi}(x')$, where $\vb*{A}$ is the positive-definite prior covariance matrix of $\vb*{w}$. Suppose that the basis functions $\phi_1,\ldots,\phi_r$ are linearly independent on $\mathcal{D}$. To characterize the RKHS associated with the finite-rank kernel, consider a finite linear combination of kernel sections,
\begin{align*}
 \sum_{i=1}^n\alpha_i\kappa(x,x_i)
 &=\vb*{\phi}^\top(x)\vb*{A}\sum_{i=1}^n\alpha_i\vb*{\phi}(x_i)\\
 &=\vb*{w}^\top\vb*{\phi}(x),
\end{align*}
where
\[
 \vb*{w}=\vb*{A}\sum_{i=1}^n\alpha_i\vb*{\phi}(x_i).
\]
We first observe that
\[
 \operatorname{span}\{\vb*{\phi}(x):x\in\mathcal{D}\}=\mathbb{R}^r.
\]
Otherwise, there would exist a nonzero vector $\vb*{c}\in\mathbb{R}^r$ orthogonal to this span, such that
\[
 \vb*{c}^\top\vb*{\phi}(x)=\sum_{j=1}^r c_j\phi_j(x)=0,\qquad\forall x\in\mathcal{D},
\]
contradicting the linear independence of the basis functions. Since $\vb*{A}$ is nonsingular, every coefficient vector $\vb*{w}\in\mathbb{R}^r$ can therefore be realized by a finite linear combination of kernel sections.

By Theorem~\ref{thm:moore-aronszajn}, the associated RKHS is the completion of the span of the kernel sections. Since this span is finite-dimensional and hence complete in the RKHS norm, the associated RKHS is
\begin{equation}\label{eq:finite-space}
 H=\operatorname{span}\{\phi_1,\ldots,\phi_r\},
\end{equation}
equipped with the inner product determined by the reproducing property.

Let $f\in H$ and write $f=\vb*{w}^\top\vb*{\phi}$. The reproducing property requires
\begin{align*}
 f(x)&=\langle f(\cdot),\kappa(\cdot,x)\rangle_H\\
 &=\langle\vb*{w}^\top\vb*{\phi}(\cdot),\vb*{\phi}^\top(\cdot)\vb*{A}\vb*{\phi}(x)\rangle_H\\
 &=\vb*{w}^\top\langle\vb*{\phi}(\cdot),\vb*{\phi}^\top(\cdot)\rangle_H\vb*{A}\vb*{\phi}(x)\\
 &=\vb*{w}^\top\vb*{\phi}(x).
\end{align*}
Here the entries of the matrix of inner products are
\[
 [\langle\vb*{\phi}(\cdot),\vb*{\phi}^\top(\cdot)\rangle_H]_{ij}:=\langle\phi_i(\cdot),\phi_j(\cdot)\rangle_H.
\]
Since this identity must hold for every $\vb*{w}\in\mathbb{R}^r$ and $x\in\mathcal{D}$, and since the vectors $\vb*{\phi}(x)$ span $\mathbb{R}^r$, the inner product is determined by
\begin{equation}\label{eq:finite-basis-inner}
 \langle\vb*{\phi},\vb*{\phi}^\top\rangle_H=\vb*{A}^{-1}.
\end{equation}
Indeed, since $H$ is finite-dimensional, the inner product on the entire space is determined by its values on the basis functions. The inner product $\langle\cdot,\cdot\rangle_H:H\times H\to\mathbb{R}$ is thus defined by
\begin{equation}\label{eq:finite-inner}
 (\vb*{w}_1^\top\vb*{\phi},\vb*{w}_2^\top\vb*{\phi})\mapsto\vb*{w}_1^\top\langle\vb*{\phi},\vb*{\phi}^\top\rangle_H\vb*{w}_2=\vb*{w}_1^\top\vb*{A}^{-1}\vb*{w}_2.
\end{equation}

With the inner product thus defined, the regularized least-squares problem \eqref{eq:rkhs-objective} of the representer theorem, after division of the objective by the positive parameter $\sigma_\epsilon^2$, becomes
\begin{equation*}
 \min_{\vb*{w}\in\mathbb{R}^r}\left\{\frac{1}{2\sigma_\epsilon^2}\|\vb*{y}-\vb*{\Phi}\vb*{w}\|^2+\frac12\|\vb*{w}\|_{\vb*{A}^{-1}}^2\right\},
\end{equation*}
which is precisely \eqref{eq:weight-map}, the variational formulation of MAP estimation in Bayesian linear regression, with $\vb*{w}_0=\vb*{0}$. Moreover, the optimal recovery problem \eqref{eq:optimal-recovery} becomes
\begin{equation*}
 \min_{\vb*{w}\in\mathbb{R}^r}\frac12\|\vb*{w}\|_{\vb*{A}^{-1}}^2,\qquad \text{subject to }\vb*{y}=\vb*{\Phi}\vb*{w},
\end{equation*}
which is the minimum-norm recovery problem \eqref{oprec1} with $\vb*{w}_0=\vb*{0}$.

\section{Kernel interpolation}\label{sec:interpolation}

The minimum-norm interpolant admits a geometric characterization as an orthogonal projection onto the span of the kernel sections at the interpolation points. This characterization yields a factorization of the pointwise interpolation error bound into a function-dependent factor and a factor determined solely by the kernel and the interpolation points. For a more extensive treatment of kernel interpolation and its error analysis, we refer to \cite[Chapter 11]{wendland2005}.

\subsection{The power function and interpolation error}

Let $f\in H$ be the function to be recovered, and suppose that its exact values are available at the interpolation points:
\begin{equation*}
		y_i=f(x_i),\qquad i=1,\ldots,n.
	\end{equation*}
Assume $\operatorname{rank}(\vb*{K})=n$. By Theorem~\ref{thm:minnorm}, the minimum-norm interpolant is
\begin{equation*}
		f^\star(x)=
		\sum_{i=1}^n
		[\vb*{K}^{-1}\vb*{y}]_i\kappa(x,x_i).
	\end{equation*}

\begin{definition}[Power function]
The \emph{power function} $P_n$ is defined as the nonnegative function satisfying
\begin{equation}\label{eq:power-function}
		P_n^2(x)=
		\kappa(x,x)
		-\vb*{\kappa}_x^\top
		\vb*{K}^{-1}\vb*{\kappa}_x,
	\end{equation}
where $\vb*{\kappa}_x=\kappa(\vb*{X},x)=(\kappa(x_1,x),\ldots,\kappa(x_n,x))^\top$. Here $\vb*{X}$ denotes the collection of interpolation points. The right-hand side is the posterior predictive variance at $x$ in the noise-free case; its nonnegativity also follows from the projection argument below.
\end{definition}

\begin{theorem}[Pointwise interpolation error]\label{thm:power}
Let the underlying function $f$ belong to the RKHS $H$ with kernel $\kappa$, and let the data consist of its exact values at points $x_1,\ldots,x_n$ for which the Gram matrix $\vb*{K}$, with entries $K_{ij}=\kappa(x_i,x_j)$, is nonsingular. For the minimum-norm interpolant and the power function defined in \eqref{eq:power-function}, the following bound holds at every point $x$ of the input domain:
\begin{equation}\label{eq:pointwise-bound}
		\boxed{
			|f(x)-f^\star(x)|
			\leq
			\|f\|_H P_n(x).
		}
	\end{equation}

\end{theorem}
\begin{proof}
To identify the interpolant with an orthogonal projection in the RKHS, define the subspace
\begin{equation*}
		V_n=
		\operatorname{span}
		\{\kappa(\cdot,x_1),\ldots,\kappa(\cdot,x_n)\}
		\subset H.
	\end{equation*}
Let $\Pi_n:H\to V_n$ be the orthogonal projection onto this finite-dimensional subspace.

Because $f^\star\in V_n$ and $f(x_i)=f^\star(x_i)$, the reproducing identity yields
\[
 \langle f-f^\star,\kappa(\cdot,x_i)\rangle_H=f(x_i)-f^\star(x_i)=0.
\]
Thus the residual belongs to the orthogonal complement,
\begin{equation*}
		f-f^\star\in V_n^\perp,
	\end{equation*}
which characterizes the interpolant and its residual as
\begin{equation}\label{eq:projection}
		\boxed{
			f^\star=\Pi_nf,
			\qquad
			f-f^\star=(\operatorname{Id}-\Pi_n)f.
		}
	\end{equation}
Here $\operatorname{Id}:H\to H$ denotes the identity operator.

The reproducing property expresses pointwise error in terms of the residual:
\begin{equation*}
		f(x)-f^\star(x)
		=
		\langle
		f-f^\star,\kappa(\cdot,x)
		\rangle_H.
	\end{equation*}
Since $f-f^\star\in V_n^\perp$, only the component of the kernel section orthogonal to the interpolation space contributes to the inner product. Thus
\begin{align*}
		f(x)-f^\star(x)
		&=
		\left\langle
		(\operatorname{Id}-\Pi_n)f,
		(\operatorname{Id}-\Pi_n)\kappa(\cdot,x)
		\right\rangle_H.
	\end{align*}
The Cauchy--Schwarz inequality and contractivity of orthogonal projection then give
\begin{align}\label{eq:cs-error}
		|f(x)-f^\star(x)|
		&\leq
		\|(\operatorname{Id}-\Pi_n)f\|_H
		\|(\operatorname{Id}-\Pi_n)\kappa(\cdot,x)\|_H
		\nonumber\\
		&\leq
		\|f\|_H
		\|(\operatorname{Id}-\Pi_n)\kappa(\cdot,x)\|_H.
	\end{align}

It remains to identify the second factor with the power function. The projection of $\kappa(\cdot,x)$ onto $V_n$ is of the form
\begin{equation*}
		\Pi_n\kappa(\cdot,x)
		=
		\sum_{i=1}^n\beta_{i,x}\kappa(\cdot,x_i).
	\end{equation*}
The orthogonality conditions and the reproducing property determine the projection coefficient vector $\vb*{\beta}_x=(\beta_{1,x},\ldots,\beta_{n,x})^\top$ through the linear system
\begin{equation*}
		\vb*{K}\vb*{\beta}_x
		=\vb*{\kappa}_x
		\quad\Longrightarrow\quad
		\vb*{\beta}_x
		=\vb*{K}^{-1}\vb*{\kappa}_x.
	\end{equation*}
By the Pythagorean identity, the squared norm of the orthogonal component is
\begin{align*}
		\|(\operatorname{Id}-\Pi_n)\kappa(\cdot,x)\|_H^2
		&=
		\|\kappa(\cdot,x)\|_H^2
		-\|\Pi_n\kappa(\cdot,x)\|_H^2
		\\
		&=
		\kappa(x,x)
		-\vb*{\kappa}_x^\top
		\vb*{K}^{-1}\vb*{\kappa}_x.
	\end{align*}
Comparison with \eqref{eq:power-function} yields
\begin{equation}\label{eq:power-projection}
		\boxed{
			\|(\operatorname{Id}-\Pi_n)\kappa(\cdot,x)\|_H=P_n(x).
		}
	\end{equation}
Substituting this identity into \eqref{eq:cs-error} proves the assertion:
\begin{equation*}
		\boxed{
			|f(x)-f^\star(x)|
			\leq\|f\|_H P_n(x).
		}
	\qedhere
	\end{equation*}
\end{proof}

\Needspace{7\baselineskip}
\subsection{An error bound using the residual norm}

In the first inequality of \eqref{eq:cs-error}, retain the residual norm $\|(\operatorname{Id}-\Pi_n)f\|_H$ rather than bounding it by $\|f\|_H$. Orthogonality makes the squared residual norm equal to $\|f\|_H^2$ minus the squared norm of the interpolant. Since the latter can be computed directly from the observations, this gives a sharper bound.

\begin{corollary}[Refined interpolation error]\label{cor:refined}
Under the hypotheses of Theorem~\ref{thm:power}, the following refinement holds at every point of the input domain:
\begin{equation}\label{eq:refined-bound}
 |f(x)-f^\star(x)|\leq
 \sqrt{\|f\|_H^2-\vb*{y}^\top\vb*{K}^{-1}\vb*{y}}\;P_n(x).
\end{equation}
\end{corollary}
\begin{proof}
The orthogonal decomposition $f=f^\star+(\operatorname{Id}-\Pi_n)f$ gives the identity
\begin{equation*}
		\|f\|_H^2
		=
		\|f^\star\|_H^2
		+\|(\operatorname{Id}-\Pi_n)f\|_H^2.
	\end{equation*}
The squared norm of the interpolant is computed using the reproducing identity:
\[
 \|f^\star\|_H^2=\vb*{\alpha}^\top\vb*{K}\vb*{\alpha}=\vb*{y}^\top\vb*{K}^{-1}\vb*{y}.
\]
Subtracting this quantity from the squared norm of the underlying function yields
\begin{equation*}
		\|(\operatorname{Id}-\Pi_n)f\|_H^2
		=
		\|f\|_H^2
		-\vb*{y}^\top\vb*{K}^{-1}\vb*{y}.
	\end{equation*}
Retaining this residual norm in \eqref{eq:cs-error} and using \eqref{eq:power-projection} gives the refined error bound \eqref{eq:refined-bound}.
\end{proof}

\begin{remark}[Posterior variance and the power function]\label{rem:variance-power}
For noise-free observations and a nonsingular Gram matrix, the posterior variance in \eqref{eq:gpr-predictive} (i.e., $x=x'\in\mathcal{D}$) coincides with the square of the power function in \eqref{eq:power-function} (with the same kernel and interpolation points). In the notation of the present section, for $x\in\mathcal{D}$,
\begin{equation*}
  \kappa^*(x,x)=P_n^2(x)\edpunct{.}
\end{equation*}
Thus the posterior standard deviation of the latent function is precisely the factor in the deterministic error estimate arising from the norm of the orthogonal residual of a kernel section, as expressed in \eqref{eq:power-projection}. The deterministic bound additionally depends on the RKHS norm of the function being recovered.
\end{remark}

\begin{remark}[Nonnegativity of the predictive variance]
For a nonsingular Gram matrix, the projection identity \eqref{eq:power-projection} shows that $\kappa^*(x,x)=P_n^2(x)\geq0$ in the noise-free case, or equivalently,
\[
 \kappa(x,x)\geq\vb*{\kappa}_x^\top\vb*{K}^{-1}\vb*{\kappa}_x.
\]
Equality holds precisely when the kernel section $\kappa(\cdot,x)$ belongs to $V_n$; in particular, it holds at the interpolation points, in agreement with Remark~\ref{rem:gpr-interpolation}.
\end{remark}

\begin{remark}[Scope of the interpolation estimates]
This section gives a geometric interpretation of kernel interpolation, which coincides with the posterior mean in GPR for a zero-mean prior and exact (noise-free) observation data with a nonsingular Gram matrix. The deterministic error estimates require the additional assumption $f\in H$. They do not directly establish corresponding bounds for noisy observations or for functions outside the RKHS.
\end{remark}

\section{Concluding remarks}\label{sec:conclusion}

\begin{figure}[htbp]
	\centering
	\includegraphics[width=\textwidth]{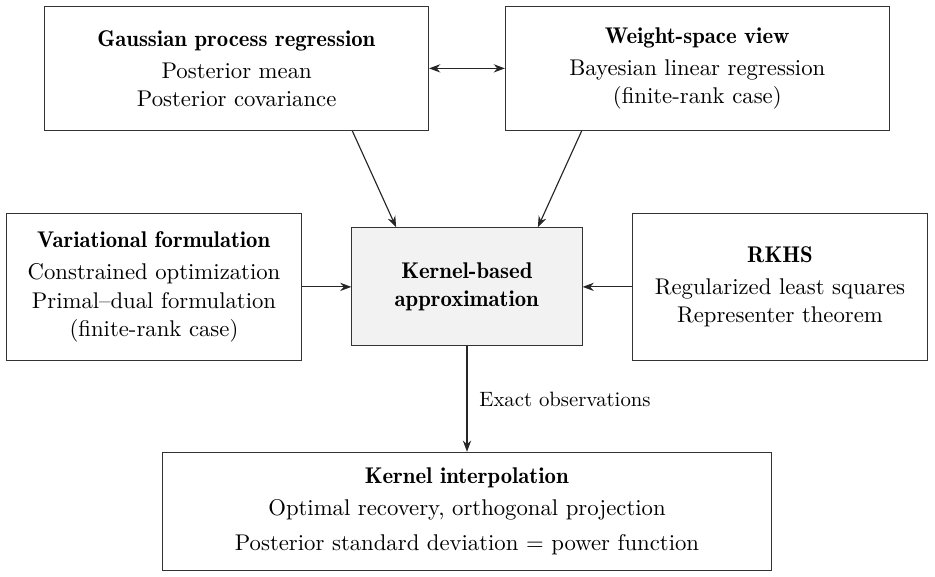}
	\caption{Connections between the probabilistic, variational,
		and approximation-theoretic perspectives on GP modeling.}
	\label{fig:connections}
\end{figure}

Throughout these notes, we have examined GP modeling from several mathematical perspectives. As summarized in Figure~\ref{fig:connections}, Bayesian inference, constrained optimization, and regularization in RKHSs, under the assumptions established in these notes, provide different routes to the same kernel-based approximation. An interesting connection emerges in the case of exact observations, where the posterior standard deviation in GPR coincides with the power function in kernel interpolation. The same mathematical quantity thus admits both a probabilistic interpretation in terms of posterior uncertainty and a deterministic interpretation in terms
of approximation error bounds. Such connections illustrate the value of understanding the mathematical structure underlying GP modeling beyond any particular formulation.

\section*{Statement on the use of AI}
\phantomsection
\addcontentsline{toc}{section}{Statement on the use of AI}
\markboth{Statement on the use of AI}{Statement on the use of AI}

The original mathematical material, derivations, and organization of these notes were developed by the author. ChatGPT (OpenAI, GPT-6) was used to assist in converting the original slides into a coherent manuscript, refining the mathematical exposition, reviewing mathematical consistency, and preparing the \LaTeX~document. The manuscript was developed through successive iterations under the author's direction. The author has reviewed the resulting material and takes full responsibility for its content.

\end{document}